\documentclass[reqno, 11pt, a4paper]{amsart}
\usepackage{amsfonts}
\usepackage{graphicx}
\usepackage{amscd,color}
\usepackage{amsmath}
\usepackage{amssymb}
\usepackage{mathtools}

\usepackage{eucal}
\usepackage{subfig}
\usepackage[pdftex]{hyperref}

\usepackage[T1]{fontenc}
\usepackage[utf8]{inputenc}
\usepackage[english]{babel}

\usepackage{cancel}  

\newtheorem{theoremletter}{Theorem}

\def\<{\left\langle}
\def\>{\right\rangle}

\newtheorem{teorema}{Theorem}[section]
\newtheorem{proposicao}[teorema]{Proposition}
\newtheorem{corolario}[teorema]{Corollary}
\newtheorem{lema}[teorema]{Lemma}

\newtheorem{observacao}[teorema]{Remark}
\newtheorem{exemplo}[teorema]{Example}

\title[Overdetermined problems in ring-shaped domains]{Ring-shaped domains and overdetermined problems in Riemannian manifolds}

\author[A. Freitas]{Allan Freitas}

\address[A. Freitas]{Federal University of Paraíba, Department of Mathematics, 58051-900, João Pessoa-PB, Brazil}

\address{Current address: University of São Paulo, Institute of Mathematics, Statistics and Computer Science,  05508-090, São Paulo-SP, Brazil}

\email{\href{mailto: allan@mat.ufpb.br}{allan@mat.ufpb.br}; \href{mailto: allan.freitas@academico.ufpb.br}{allan.freitas@academico.ufpb.br}; \href{mailto: allan.freitas@ime.usp.br}{allan.freitas@ime.usp.br}}

\author[A. Roncoroni]{Alberto Roncoroni}
\address[A. Roncoroni]{Dipartimento di Matematica, Politecnico di Milano, Piazza Leonardo da Vinci 32, 20133, Milano, Italy.}
\email{alberto.roncoroni@polimi.it}

\author[M. Santos]{Márcio Santos}
\address[M. Santos]{Departamento de Matemática, Universidade Federal da Paraíba, Cidade Universitária, 58051-900, João Pessoa, Paraíba, Brazil.}
\email{marcio.santos@academico.ufpb.br}



\begin{document}

\begin{abstract}
We study an overdetermined problem in ring-shaped domains of Riemannian manifolds, where the solution is constant and has constant normal derivative on each boundary component. We prove a maximum principle for suitable $P$-functions under a lower Ricci bound and show that its equality case forces the solution to be harmonic and the annulus to be a truncated metric cone. If the manifold has nonnegative Ricci curvature and carries a closed conformal vector field for which the boundary is star-shaped, an integral condition on the conformal factor yields this rigidity. The two-dimensional case has features of its own and is treated separately.
\end{abstract}

\maketitle

\section{Introduction}

Let $(M^n,g)$, $n\ge2$, be a Riemannian manifold, let
$\Omega_1\Subset\Omega_0\subset M$ be bounded domains with smooth boundary such
that $\Omega=\Omega_0\setminus\overline\Omega_1$ is connected, set
$\Gamma_i=\partial\Omega_i$, and let $\nu_i$ be the unit normal to $\Gamma_i$
pointing out of $\Omega_i$. We study the overdetermined problem
\begin{equation}\label{intro_problem}
\Delta u=\Phi(u)\ \text{in }\Omega,\quad
u=0\ \text{on }\Gamma_0,\quad
u=1\ \text{on }\Gamma_1,\quad
\frac{\partial u}{\partial\nu_i}=-c_i\ \text{on }\Gamma_i\ (i=0,1),
\end{equation}
where $c_1>c_0>0$ are constants. When $\Phi\equiv0$, $u$ is the electrostatic
potential of a condenser whose plates $\Gamma_1$ and $\Gamma_0$ are kept at
potentials $1$ and $0$, as in the work of Payne and
Philippin~\cite{PhilippinPayne1989} and of Philippin~\cite{Philippin1990}. By
Gauss' law (see, e.g.,~\cite[Section~1.6]{Jackson}), the charge density on each plate is proportional to
$|\partial u/\partial\nu_i|$, so \eqref{intro_problem} asks for the condensers
whose plates carry a uniformly distributed charge; the total charges are
opposite, since $c_0|\Gamma_0|=c_1|\Gamma_1|$. In $\mathbb R^n$ the expected
answer is that $\Omega$ is a spherical annulus and $u$ is radial.

This question is the ring-shaped analogue of Serrin's
problem~\cite{Serrin1971}. Weinberger~\cite{Weinberger1971} gave a short proof
of Serrin's theorem combining a $P$-function, that is, a combination of $u$
and $|\nabla u|^2$ satisfying a maximum principle, with a Pohozaev identity,
and Payne and Philippin developed this method
systematically~\cite{P.P.1,PhilippinPayne1989}; in particular,
in~\cite{P.P.1} they studied maximum principles for functions of the form
$|\nabla u|^2/f(u)$, with $u$ harmonic, under a log-concavity condition on
$f$. For the condenser problem in $\mathbb R^n$, symmetry was obtained by
Philippin~\cite{Philippin1990} by means of $P$-functions and integral
identities, the two-dimensional case being related to the conformal capacity
problem~\cite{PhilippinPayne1989}, and by Alessandrini~\cite{Alessandrini1992}
via the method of moving planes; see also~\cite{Reichel1997,Sirakov2001} for
related exterior problems. Overdetermined problems in ring-shaped domains have
recently received attention: Kamburov and
Sciaraffia~\cite{KamburovSciaraffia2021} constructed non-radial annular
domains carrying solutions of $-\Delta u=1$ that are constant and have
constant normal derivative on each boundary component, and Agostiniani,
Borghini and Mazzieri~\cite{ABM2025} studied the Serrin problem
$\Delta u=-2$, $u=0$ on $\partial\Omega$, with locally constant Neumann data in
planar ring-shaped domains, obtaining rotational symmetry under additional
assumptions on the set of maximum points of $u$; see
also~\cite{ABBM2025,AgostinianiBernardini2026}.

The method of moving planes requires a large group of isometries and is not
available in a general Riemannian manifold, whereas the $P$-function approach
can be carried over to Riemannian settings; for Serrin's problem this has
been done in space forms~\cite{cv,QiuXia2015}, in model and warped product
manifolds~\cite{Roncoroni2018,FR_2022}, in manifolds endowed with a conformal vector field~\cite{FAM_2023,AFM} and in weighted Riemannian manifolds \cite{AC}.

In this paper we develop the $P$-function method for \eqref{intro_problem} and, in particular, we identify precisely its equality cases.

\subsection*{A maximum principle and its equality case}
Our first result is a maximum principle for $P=|\nabla u|^2/f(u)$ in the
presence of a lower bound on the Ricci curvature, together with a description
of its equality case.

\begin{theoremletter}[see Theorem~\ref{rigidity1}]\label{thmA}
Let $(M^n,g)$, $n\ge2$, be a Riemannian manifold with
$\operatorname{Ric}\ge(n-1)k\,g$, let $\Omega\subset M$ be a connected domain,
and let $u\in C^3(\Omega)$ solve $\Delta u=\Phi(u)$ in $\Omega$. Let $f$ be a
positive function satisfying
\[
ff''-\frac{n}{2(n-1)}(f')^2\le0
\qquad\text{and}\qquad
-\frac{n+1}{n-1}\frac{f'}{f}\,\Phi+2\Phi'+2(n-1)k\ge0
\qquad\text{on }u(\Omega).
\]
If $P=|\nabla u|^2/f(u)$ attains its maximum in $\Omega$, then $P$ is
constant. If, in addition, $u$ is nonconstant, then $u$ is harmonic, $k=0$,
$\operatorname{Ric}(\nabla u,\nabla u)\equiv0$, and the first inequality is an
equality on $u(\Omega)$.
\end{theoremletter}

In particular, in the equality case $f$ is, up to a constant factor, either
constant, or $|u+\alpha|^{2(n-1)/(n-2)}$ for $n\ge3$, or $e^{\beta u}$ for
$n=2$. For the condenser problem these choices lead to conical configurations:
$\overline\Omega$ is a truncated metric cone and $u$ is radial
(Theorems~\ref{thm:annular-rigidity} and~\ref{thm:annular-rigidity-n2}). For
$n\ge3$ the relevant quantity is $|\nabla u|(u+\alpha)^{-\frac{n-1}{n-2}}$,
closely related to the function $|\nabla u|\,u^{-\frac{n-1}{n-2}}$ used for
capacitary potentials of exterior domains in~\cite{AgostinianiMazzieri2015,AFM2020},
where conical configurations also appear in the equality cases. For $n=2$ the
condition on $f$ is the log-concavity condition of Payne and
Philippin~\cite{P.P.1}, and the maximum principle follows from an exact
identity (see \eqref{exact_n2}).

\subsection*{The overdetermined problem}
To obtain rigidity for \eqref{intro_problem} we assume that $M$ carries a
closed conformal vector field $X$, i.e.\ $\nabla X=\varphi\,\mathrm{Id}$ for
some function $\varphi$. This includes the position vector field of
$\mathbb R^n$, the radial fields of space forms and of rotationally symmetric
manifolds, and the radial field of a metric cone. Our main result is the
following.

\begin{theoremletter}[see Theorem~\ref{rigidity2}]\label{thmB}
Let $(M^n,g)$, $n\ge3$, be a Riemannian manifold with
$\operatorname{Ric}\ge0$, endowed with a closed conformal vector field $X$
with conformal factor $\varphi$, and let $u$ be a solution of
\eqref{intro_problem} with $\Phi\equiv0$. Assume that $\Gamma_0$ and
$\Gamma_1$ are strictly star-shaped with respect to $X$ and that
\[
 \frac1{|\Gamma_1|}\int_{\Gamma_1}\varphi
 \le\frac1{|\Gamma_0|}\int_{\Gamma_0}\varphi .
\]
Then $\overline\Omega$ is isometric to a truncated cone
$([r_1,r_0]\times\Sigma,\,dr^2+r^2h)$ over a closed manifold
$(\Sigma^{n-1},h)$ with $\operatorname{Ric}_h\ge(n-2)h$, the plates
$\Gamma_0$ and $\Gamma_1$ are the cross-sections $\{r_0\}\times\Sigma$ and
$\{r_1\}\times\Sigma$, and $u$ is radial.
\end{theoremletter}

Moreover, the cone is centered at the zero of $X$, unless $\overline\Omega$ is
a Euclidean annulus (Proposition~\ref{prop_position}). Hence, in
$\mathbb R^n$, star-shaped plates are concentric spheres, which recovers,
under star-shapedness, the symmetry of condensers~\cite{Philippin1990,Alessandrini1992};
and in a rotationally symmetric manifold with nonnegative Ricci curvature
which is not flat, every such solution is radial (Corollary~\ref{cor_rot}).
The integral condition cannot be dropped, as the radial solutions on geodesic
annuli of the round hemisphere show (Remark~\ref{rem_sphere}).

The proof has three main steps: the integral condition, combined with a
maximum principle for $\langle X,\nabla u\rangle$, forces $\varphi$ to be
constant on $\overline\Omega$; a Pohozaev-type identity and the Minkowski
formula, together with Hopf's lemma, show that the $P$-function is constant;
and the equality case of Theorem~\ref{thmA} gives the cone
structure~\cite{CheegerColding1996}.

\subsection*{The two-dimensional case}
Dimension two has an interest of its own and is treated separately. The
exponent $\frac{2(n-1)}{n-2}$ is no longer defined, the relevant $P$-function
is $|\nabla u|^2e^{-\beta u}$, which satisfies an exact identity, and the
Pohozaev identity has no interior term. We prove the following.

\begin{theoremletter}[see Theorem~\ref{rigidity_n2}]\label{thmC}
Let $(M^2,g)$ be a surface with nonnegative Gaussian curvature, endowed with a
closed conformal vector field $X$, and let $u$ be a solution of
\eqref{intro_problem} with $\Phi\equiv0$. If $\Gamma_0$ and $\Gamma_1$ are
strictly star-shaped with respect to $X$ and the integral condition of
Theorem~\ref{thmB} holds, then $\Omega$ is flat and $\overline\Omega$ is
isometric to an annulus $\{r_1\le r\le r_0\}$ of a flat cone, with
$u=\log(r/r_0)/\log(r_1/r_0)$ and $r_i=\big(c_i\log(c_1/c_0)\big)^{-1}$.
\end{theoremletter}

By the Gauss--Bonnet formula, the angle of this cone is at most $2\pi$, and it
equals $2\pi$, that is, $\overline\Omega$ is a Euclidean annulus, if and only
if the Gaussian curvature vanishes on the whole region enclosed by $\Gamma_0$
(Remark~\ref{rem_angle_n2}).

The paper is organized as follows. In Section 2 we fix the setting and notation, and recall the Bochner formula. Section~\ref{sec_maxprin} contains the maximum principle,
its equality case, and the cone structure for $n\ge3$. In
Section~\ref{sec_pohozaev} we establish a Pohozaev-type identity in the
presence of a closed conformal vector field and prove Theorem~\ref{thmB}.
Section~\ref{sec_n2} is devoted to the two-dimensional case and to the proof
of Theorem~\ref{thmC}.

\section{Setting and notation}\label{sec_prelim}

\subsection*{The problem}
Throughout the paper, $\Omega_0$ and $\Omega_1$ are bounded domains with
smooth boundary in a Riemannian manifold $(M^n,g)$, $n\ge2$, with
$\overline\Omega_1\subset\Omega_0$, and the ring-shaped domain
$\Omega:=\Omega_0\setminus\overline\Omega_1$ is connected. We write
$\Gamma_i:=\partial\Omega_i$, denote by $\nu_i$ the unit normal to $\Gamma_i$
pointing out of $\Omega_i$, and by $\eta$ the outward unit normal to $\Omega$;
thus $\eta=\nu_0$ on $\Gamma_0$ and $\eta=-\nu_1$ on $\Gamma_1$. We consider
the overdetermined problem
\begin{equation}\label{overelect}
\begin{cases}
\Delta u = \Phi(u) & \text{in } \Omega, \\
u = 0 & \text{on } \Gamma_0, \\
u = 1 & \text{on } \Gamma_1, \\
\frac{\partial u}{\partial \nu_i} = -c_i & \text{on } \Gamma_i, \quad i = 0, 1,
\end{cases}
\end{equation}
where \( c_1 > c_0 > 0 \) are given constants. Integrating $\Delta u$ over
$\Omega$ shows that, in the harmonic case $\Phi\equiv0$, the flux of $u$
through the two plates is the same: $c_0|\Gamma_0|=c_1|\Gamma_1|$.

\subsection*{Conventions}
We write $\langle\cdot,\cdot\rangle=g$, $\nabla^2u$ for the Hessian of $u$,
and $\Delta u=\operatorname{tr}_g\nabla^2u$. In local coordinates,
$u_i=\partial_i u$,
$u_{ij}=\nabla_j\nabla_i u=\partial_i\partial_j u-\Gamma^m_{ij}u_m$ and
$u_{ijk}=\nabla_k u_{ij}$, so that the last index corresponds to the last
covariant derivative. The curvature is
\begin{equation}
  R(X,Y)Z=\nabla_X\nabla_YZ-\nabla_Y\nabla_XZ-\nabla_{[X,Y]}Z,
\end{equation}
with components
\begin{equation}
  R(\partial_i,\partial_j)\partial_l=R_{ijl}{}^{m}\,\partial_m,
  \qquad
  R_{ijkl}=g\big(R(\partial_i,\partial_j)\partial_l,\partial_k\big)
  =g_{km}R_{ijl}{}^{m},
\end{equation}
and Ricci tensor $\mathrm{Ric}_{ik}=g^{jl}R_{ijkl}$. 

\subsection*{Commutation rule and Bochner formula}
The Ricci identity for the $1$-form $du$ reads
\begin{equation}
  u_{ijk}-u_{ikj}=-R_{kjti}\,u^{t}.
\end{equation}
Since $u_{ijk}=u_{jik}$, applying this identity to $u_{jik}-u_{jki}$ gives
$u_{ijk}=u_{jki}+R_{iktj}u^t$; contracting with $g^{jk}$ and using the
symmetries of $R_{ijkl}$, we obtain
\begin{equation}\label{commutation}
  u_{ikk}=u_{kki}+u_t R_{tkik}
  \quad\Longleftrightarrow\quad
  g^{jk}u_{ijk}=\nabla_i(\Delta u)+\mathrm{Ric}_{it}\,u^{t},
\end{equation}
where $u_{ikk}:=g^{jk}u_{ijk}$, $u_{kki}:=g^{jk}u_{jki}=\nabla_i\Delta u$
and $u_tR_{tkik}:=g^{jk}R_{tjik}u^t=\mathrm{Ric}_{it}u^t$. Contracting
\eqref{commutation} with $u^i$ gives the Bochner formula
\begin{equation}\label{bochner}
  \frac12\Delta|\nabla u|^2
  =|\nabla^2u|^2+\langle\nabla u,\nabla\Delta u\rangle
  +\operatorname{Ric}(\nabla u,\nabla u).
\end{equation}

\section{\texorpdfstring{A maximum principle for $P$-functions}{A maximum principle for P-functions}}\label{sec_maxprin}

We first prove a maximum principle for $P$-functions of the form
$|\nabla u|^2/f(u)$, where $u$ solves $\Delta u=\Phi(u)$, and describe its
equality case.

\begin{teorema}\label{rigidity1}
Let $(M^n,g)$, $n\ge2$, be a Riemannian manifold satisfying \(
\operatorname{Ric}_g \geq (n-1)k\,g
\) for some constant $k\in\mathbb{R}$, and let $\Omega\subset M$ be a
connected domain. Suppose that \(u\in C^3(\Omega) \)
satisfies
\begin{equation}\label{eqn_1}
\Delta u=\Phi(u)\qquad\text{in }\Omega,
\end{equation}
where $\Phi\in C^1(I)$ and $I:=u(\Omega)$. Let
$f\in C^2(I)$ be a positive function satisfying
\begin{equation}\label{condf}
ff''-\frac{n}{2(n-1)}(f')^2\leq0
\qquad\text{on }I,
\end{equation}
and assume that
\begin{equation}\label{condphi}
-\frac{n+1}{n-1}\frac{f'}{f}\,\Phi
+2\Phi'
+2(n-1)k
\geq0
\qquad\text{on }I.
\end{equation}
Define
\[
P:=\frac{|\nabla u|^2}{f(u)}.
\]
If $P$ attains its maximum at some interior point $x_0\in\Omega$, then $P$ is
constant in $\Omega$. If, in addition, $u$ is nonconstant, then
$\nabla u\neq0$ in $\Omega$, $\Phi\equiv0$ on $I$ (so that $u$ is harmonic),
$k=0$, $\operatorname{Ric}(\nabla u,\nabla u)\equiv0$ in $\Omega$, and equality
holds in \eqref{condf} on $I$. Consequently, on $I$, $f$ is either constant or
a constant multiple of $|u+\alpha|^{\frac{2(n-1)}{n-2}}$ for some
$\alpha\in\mathbb R$ if $n\ge3$, and a constant multiple of $e^{\beta u}$ for
some $\beta\in\mathbb R$ if $n=2$.
\end{teorema}

\begin{proof}
Throughout the proof, we write \(f=f(u)\), with \(f'\) and \(f''\)
denoting derivatives of \(f\) with respect to \(u\). We use an orthonormal
frame and the convention that repeated indices are summed.

Since \(f>0\), we have \(P\geq0\), and
\[
P=0 \quad\Longleftrightarrow\quad \nabla u=0.
\]
Let
\[
U:=\{x\in\Omega:\nabla u(x)\neq0\}.
\]
Thus, \(U\) is an open subset of \(\Omega\).

\medskip
\noindent\textit{Step 1: The Laplacian of \(P\).}

A direct computation gives
\begin{equation}\label{der_P}
P_{k}=2f^{-1}u_{i}u_{ik}
-f^{-2}f'|\nabla u|^{2}u_{k},
\end{equation}
and
\begin{align*}
P_{kj}={}&2f^{-1}u_{i}u_{ikj}
+2f^{-1}u_{ik}u_{ij}
-2f^{-2}f'u_{ik}u_{i}u_{j}
-2f^{-2}f'u_{ij}u_{i}u_{k}\\
&-(f^{-2}f')'|\nabla u|^{2}u_{k}u_{j}
-f^{-2}f'|\nabla u|^{2}u_{kj}.
\end{align*}
Taking the trace, we obtain
\begin{align}
\Delta P={}&2f^{-1}u_{i}u_{ikk}
+2f^{-1}u_{ik}u_{ik}
-4f^{-2}f'u_{ik}u_{i}u_{k}
\notag\\
&-(f^{-2}f')'|\nabla u|^{4}
-f^{-2}f'|\nabla u|^{2}\Delta u .
\label{lap_P0}
\end{align}
By the commutation formula
\[
u_{ikk}=u_{kki}+u_tR_{tkik},
\]
together with \(\Delta u=\Phi(u)\) and
\(\operatorname{Ric}\geq(n-1)kg\), we obtain
\[
u_i u_{ikk}
=
u_i(\Delta u)_i+\operatorname{Ric}(\nabla u,\nabla u)
\geq
\big(\Phi'(u)+(n-1)k\big)|\nabla u|^2.
\]
Note that only the inequality $\operatorname{Ric}(\nabla u,\nabla u)\geq(n-1)k|\nabla u|^2$ is used.

For convenience, set
\[
F:=|\nabla u|^2,\qquad
A:=u_{ik}u_i u_k,\qquad
Q:=u_{ik}u_k u_{ij}u_j,\qquad
S:=P_k u_k.
\]
Thus,
\[
A=\nabla^2u(\nabla u,\nabla u),
\qquad
Q=|\nabla^2u(\nabla u,\cdot)|^2,
\qquad
S=\langle\nabla P,\nabla u\rangle.
\]
Then \eqref{lap_P0} yields
\begin{equation}\label{lap_P}
\begin{aligned}
\Delta P\geq{}&
2f^{-1}u_{ik}u_{ik}
-4f^{-2}f'A
-(f^{-2}f')'F^2\\
&-f^{-2}f'\Phi(u)F
+2f^{-1}\big[\Phi'(u)+(n-1)k\big]F .
\end{aligned}
\end{equation}

\medskip
\noindent\textit{Step 2: An algebraic inequality.}

On \(U\), we have \(F>0\). Consider the tensor
\[
b_{ij}
=
u_{ij}
-\frac{u_{ik}u_k u_j}{F}
+\frac{1}{n-1}\frac{A}{F}
\left(g_{ij}-\frac{u_i u_j}{F}\right).
\]
Since \(b_{ij}b_{ij}\geq0\), a direct expansion gives
\begin{equation}\label{ineq1}
u_{ij}u_{ij}
\geq
\frac{1}{n-1}\frac{A^2}{F^2}
+\frac{Q}{F}
-\frac{2}{n-1}\Delta u\,\frac{A}{F}.
\end{equation}
Using \(\Delta u=\Phi(u)\) in \eqref{lap_P}, we therefore obtain on \(U\)
\begin{equation}\label{ineqLapP}
\begin{aligned}
\Delta P\geq{}&
f^{-1}\left(
\frac{2A^2}{(n-1)F^2}
+\frac{2Q}{F}
-\frac{4}{n-1}\Phi(u)\frac{A}{F}
\right)
-4f^{-2}f'A\\
&-(f^{-2}f')'F^2
-f^{-2}f'\Phi(u)F
+2f^{-1}\big[\Phi'(u)+(n-1)k\big]F .
\end{aligned}
\end{equation}

\medskip
\noindent\textit{Step 3: Expressing \(A\) and \(Q\) in terms of \(\nabla P\).}

Contracting \eqref{der_P} with \(u_k\), we obtain
\begin{equation}\label{ident1}
A=\frac{f}{2}S+\frac{f'}{2f}F^2.
\end{equation}
Moreover,
\begin{align*}
|\nabla P|^2
&=
4f^{-2}Q
-4f^{-3}f'FA
+f^{-4}(f')^2F^3\\
&=
4f^{-2}Q
-4f^{-3}f'F
\left(\frac{f}{2}S+\frac{f'}{2f}F^2\right)
+f^{-4}(f')^2F^3\\
&=
4f^{-2}Q
-2f^{-2}f'FS
-f^{-4}(f')^2F^3.
\end{align*}
Hence
\begin{equation}\label{ident2}
Q
=
\frac{f^2}{4}|\nabla P|^2
+\frac{f'}{2}FS
+\frac{(f')^2}{4f^2}F^3.
\end{equation}

\medskip
\noindent\textit{Step 4: A differential inequality for \(P\).}

Substituting \eqref{ident1} and \eqref{ident2} into the corresponding terms in
\eqref{ineqLapP}, we obtain
\begin{align*}
\frac{2A^2}{(n-1)fF^2}
&=
\frac{fS^2}{2(n-1)F^2}
+\frac{f'S}{(n-1)f}
+\frac{(f')^2F^2}{2(n-1)f^3},\\
\frac{2Q}{fF}
&=
\frac{f|\nabla P|^2}{2F}
+\frac{f'S}{f}
+\frac{(f')^2F^2}{2f^3},\\
-\frac{4}{n-1}\frac{\Phi(u)A}{fF}
&=
-\frac{2\Phi(u)S}{(n-1)F}
-\frac{2f'\Phi(u)F}{(n-1)f^2},\\
-4f^{-2}f'A
&=
-\frac{2f'S}{f}
-\frac{2(f')^2F^2}{f^3}.
\end{align*}
Since
\[
(f^{-2}f')'
=
f^{-2}f''-2f^{-3}(f')^2,
\]
the terms involving \(S\) combine into
\[
-\left[
\frac{n-2}{n-1}\frac{f'}{f}
+\frac{2\Phi(u)}{(n-1)F}
\right]S.
\]
Consequently,
\begin{align*}
\Delta P\geq{}&
\frac{fS^2}{2(n-1)F^2}
+\frac{f|\nabla P|^2}{2F}
-\left[
\frac{n-2}{n-1}\frac{f'}{f}
+\frac{2\Phi(u)}{(n-1)F}
\right]S\\
&+f^{-3}
\left[
\frac{n}{2(n-1)}(f')^2-ff''
\right]F^2\\
&+f^{-1}
\left[
-\frac{n+1}{n-1}f^{-1}f'\Phi(u)
+2\Phi'(u)+2(n-1)k
\right]F.
\end{align*}

The first two terms on the right-hand side are nonnegative. Define, on \(U\),
\begin{equation}\label{defW}
W_k
=
\left[
\frac{n-2}{n-1}\frac{f'(u)}{f(u)}
+\frac{2\Phi(u)}{(n-1)|\nabla u|^2}
\right]u_k.
\end{equation}
Then
\[
P_kW_k
=
\left[
\frac{n-2}{n-1}\frac{f'}{f}
+\frac{2\Phi(u)}{(n-1)F}
\right]S.
\]
Therefore,
\begin{align*}
\Delta P+P_kW_k\geq{}&
f^{-3}
\left[
\frac{n}{2(n-1)}(f')^2-ff''
\right]|\nabla u|^4\\
&+
f^{-1}
\left[
-\frac{n+1}{n-1}f^{-1}f'\Phi(u)
+2\Phi'(u)+2(n-1)k
\right]|\nabla u|^2.
\end{align*}
By \eqref{condf} and \eqref{condphi}, both coefficients on the right-hand side are nonnegative. Hence
\begin{equation}\label{max_prin}
\Delta P+\langle W,\nabla P\rangle\geq0
\qquad\text{on }U.
\end{equation}

\medskip
\noindent\textit{Step 5: Conclusion.}

Let
\[
\mathcal M:=\max_{\Omega}P=P(x_0).
\]

If \(\mathcal M=0\), then \(P\equiv0\) in \(\Omega\), since \(P\geq0\). Hence \(P\) is constant and there is nothing to prove.

Suppose now that \(\mathcal M>0\). In particular,
\[
\nabla u(x_0)\neq0,
\]
so \(x_0\in U\). Let
\[
\mathcal S:=\{x\in\Omega:P(x)=\mathcal M\}.
\]
Then \(\mathcal S\) is nonempty and closed in \(\Omega\), and, since \(\mathcal M>0\),
\[
\mathcal S\subset U.
\]

Fix \(x\in\mathcal S\). Since \(U\) is open, there exists a connected open neighbourhood
\(V\) of \(x\) with $\overline V\subset U$ compact. On \(V\), the vector field \(W\) is continuous and bounded, and
\eqref{max_prin} is a linear differential inequality of the form
\[
\Delta P+\langle W,\nabla P\rangle\geq0.
\]
Moreover, \(P\leq\mathcal M\) in \(V\) and \(P(x)=\mathcal M\). By the strong maximum
principle,
\[
P\equiv\mathcal M\qquad\text{on }V.
\]
Thus every point of \(\mathcal S\) is an interior point of \(\mathcal S\), and therefore
\(\mathcal S\) is open in \(\Omega\). Since \(\mathcal S\) is nonempty, open, and closed, and
\(\Omega\) is connected, we conclude that \(\mathcal S=\Omega\). Hence \(P\equiv\mathcal M\quad\text{in }\Omega.\) In particular, since \(\mathcal M>0\), \(u\) has no critical points in \(\Omega\).

\medskip
\noindent\textit{Step 6: The equality case.}

The computation in Steps~1--4 gives an identity, since only two
inequalities were used there, namely
$\operatorname{Ric}(\nabla u,\nabla u)\ge(n-1)k|\nabla u|^2$ and
\eqref{ineq1}, and a direct expansion shows that the difference between the
two sides of \eqref{ineq1} is exactly $|b|^2=b_{ij}b_{ij}$. Hence, on $U$,
\begin{align*}
\Delta P+\langle W,\nabla P\rangle
={}&\frac2f\,|b|^2+\frac2f\big(\operatorname{Ric}-(n-1)k\,g\big)(\nabla u,\nabla u)
+\frac{f\,\langle\nabla P,\nabla u\rangle^2}{2(n-1)|\nabla u|^4}\\
&+\frac{f\,|\nabla P|^2}{2|\nabla u|^2}
+\frac{|\nabla u|^4}{f^{3}}\Big[\frac{n}{2(n-1)}(f')^2-ff''\Big]\\
&+\frac{|\nabla u|^2}{f}\Big[-\frac{n+1}{n-1}\frac{f'}{f}\,\Phi+2\Phi'+2(n-1)k\Big],
\end{align*}
and all the terms on the right-hand side are nonnegative under \eqref{condf}
and \eqref{condphi}. Moreover, $\operatorname{tr}b=\Delta u$.

Assume now that $u$ is nonconstant. By Step~5, $P$ is constant, and $P>0$
because $u$ is nonconstant; hence $U=\Omega$ and the left-hand side vanishes, so every term
on the right-hand side vanishes. In particular $b\equiv0$, so
$\Delta u=\operatorname{tr}b\equiv0$ and $\Phi\equiv0$ on the interval $u(\Omega)$. Then $\Phi'\equiv0$ there, the last bracket reduces to
$2(n-1)k$, and $k=0$. The remaining terms give
$\operatorname{Ric}(\nabla u,\nabla u)\equiv0$ and equality in \eqref{condf}.
Writing $y=(\log f)'$, equality in \eqref{condf} reads
$y'=-\frac{n-2}{2(n-1)}\,y^2$. Hence, if $n\ge3$, either $y\equiv0$ or
$y=\frac{2(n-1)}{(n-2)(u+\alpha)}$ for some $\alpha\in\mathbb R$, while $y$ is
constant if $n=2$; this gives the stated form of $f$.
\end{proof}

\begin{corolario}[Equality case for the condenser problem]\label{rem_equality}
Let the assumptions of Theorem~\ref{rigidity1} hold, let $u$ be a solution
of \eqref{overelect}, let $f$ be positive and continuous on $[0,1]$, and assume
that $P$ attains its maximum in $\Omega$. Then $f$ is a constant multiple of
$(u+\alpha)^{\frac{2(n-1)}{n-2}}$ with $\alpha$ given by \eqref{defalpha} if
$n\ge3$, and of $e^{\beta u}$ with $\beta=2\log(c_1/c_0)$ if $n=2$.
\end{corolario}

\begin{proof}
Since $u=0$ on $\Gamma_0$ and $u=1$ on $\Gamma_1$, $u$ is nonconstant, so
Theorem~\ref{rigidity1} applies and $f$ has one of the forms listed there.
Since $u=i$ and $|\nabla u|=c_i$ on $\Gamma_i$, the
constant value of $P$ is $c_0^2/f(0)=c_1^2/f(1)$; as $c_1>c_0$, $f$ is not
constant. If $n=2$, then $f=Ce^{\beta u}$ and $e^\beta=(c_1/c_0)^2$. If $n\ge3$,
then $f=C|u+\alpha|^p$ with $p=\frac{2(n-1)}{n-2}$, and the positivity of $f$
on $[0,1]$ gives $\alpha\notin[-1,0]$. Moreover
$|1+\alpha|/|\alpha|=(c_1/c_0)^{2/p}>1$, which excludes $\alpha<-1$; hence
$\alpha>0$, and solving for $\alpha$ gives \eqref{defalpha}.
\end{proof}


For $n\ge3$ and $f=(u+\alpha)^{\frac{2(n-1)}{n-2}}$, the equality case can
be described geometrically as follows; see Section~\ref{sec_n2} for the $n=2$ case.

\begin{teorema}\label{thm:annular-rigidity}
Let $(M^n,g)$, $n\geq 3$, be a Riemannian manifold with $\operatorname{Ric}_g\geq (n-1)k g$, and let
$\Omega_0$, $\Omega_1$, $\Omega$, $\Gamma_i$ and $\nu_i$ be as above. Let
$c_1>c_0>0$ and set
\begin{equation}\label{defalpha}
\alpha=\frac{1}{(c_1/c_0)^{\frac{n-2}{n-1}}-1}>0 .
\end{equation}
Suppose that there is a
function $u\in C^3(\Omega)\cap C^2(\overline\Omega)$, with $u+\alpha>0$, such
that
\[
 \Delta u=\frac{k(n-1)(n-2)}{3}(u+\alpha)\qquad\text{in }\Omega,
\]
and
\[
 \begin{aligned}
  u=0,\qquad &u_{\nu_0}=-c_0 &&\text{on }\Gamma_0,\\
  u=1,\qquad &u_{\nu_1}=-c_1 &&\text{on }\Gamma_1.
 \end{aligned}
\]
Define
\[
 P=\frac{|\nabla u|^2}{(u+\alpha)^{\frac{2(n-1)}{n-2}}}.
\]
If $P$ attains its maximum at an interior point of
$\Omega$, then $k=0$, $\Gamma_0$ and $\Gamma_1$ are connected, and
there exists a closed connected Riemannian manifold $(\Sigma^{n-1},h)$ such
that
\[
 (\overline\Omega,g)\cong
 \bigl([r_1,r_0]\times\Sigma,\,dr^2+r^2h\bigr),
 \qquad
 \operatorname{Ric}_h\geq (n-2)h,
\]
where
\[
 \kappa=c_1^{\frac{n-2}{n-1}}-c_0^{\frac{n-2}{n-1}}>0,
 \qquad
 r_i=\frac{n-2}{\kappa}c_i^{-\frac1{n-1}}.
\]
Under this identification, $\Gamma_i=\{r_i\}\times\Sigma$ and
\[
 u(r)=\frac{r^{2-n}-r_0^{2-n}}{r_1^{2-n}-r_0^{2-n}},
 \qquad
 \alpha=\frac{r_0^{2-n}}{r_1^{2-n}-r_0^{2-n}}.
\]
\end{teorema}

\begin{proof}
Set $q=|\nabla u|$ and
\[
 f=(u+\alpha)^{\frac{2(n-1)}{n-2}}.
\]
The Bochner formula, together with the equation satisfied by $u$, gives
\begin{align}
 \Delta P+\frac{2}{u+\alpha}\langle\nabla u,\nabla P\rangle
 &=\frac{2}{f}\left|
 \nabla^2u-\frac{n}{(n-2)(u+\alpha)}\,du\otimes du
 +\frac{q^2}{(n-2)(u+\alpha)}\,g
 \right|^2\notag\\
 &\quad+\frac{2}{f}
 \bigl(\operatorname{Ric}_g-(n-1)kg\bigr)(\nabla u,\nabla u).\label{bochner_P}
\end{align}
Hence $LP\ge0$ in $\Omega$, where
$L=\Delta+\frac{2}{u+\alpha}\langle\nabla u,\nabla\,\cdot\,\rangle$ is an
elliptic operator with smooth coefficients (note that \eqref{bochner_P} holds
also at the critical points of $u$). Since $P$ attains an interior
maximum, the strong maximum principle implies that $P$ is constant. Moreover, $P>0$, because
$|\nabla u|=c_i>0$ on $\Gamma_i$. Thus $q>0$ on $\overline\Omega$, and equality
holds in the preceding identity. In particular,
\begin{equation}\label{eq:hessian-equality}
 \nabla^2u=
 \frac{n}{(n-2)(u+\alpha)}\,du\otimes du
 -\frac{q^2}{(n-2)(u+\alpha)}\,g.
\end{equation}
Taking the trace in \eqref{eq:hessian-equality} yields $\Delta u=0$. The
equation for $u$, together with $u+\alpha>0$, therefore gives $k=0$; hence
$\operatorname{Ric}_g\geq0$ on $\Omega_0$.

The constancy of $P$ also gives
\[
 dq=\frac{n-1}{n-2}\frac{q}{u+\alpha}\,du.
\]
Hence $q^{\frac{n-2}{n-1}}=B(u+\alpha)$ for some constant $B>0$, and
evaluating on $\Gamma_0$ and using \eqref{defalpha} we obtain
\begin{equation}\label{eq:q-u-relation}
 q^{\frac{n-2}{n-1}}=\kappa(u+\alpha),
 \qquad
 \kappa=c_1^{\frac{n-2}{n-1}}-c_0^{\frac{n-2}{n-1}}=\frac{c_0^{\frac{n-2}{n-1}}}{\alpha}.
\end{equation}
Consider the conformal metric
\[
 \widetilde g=q^{\frac{n}{n-1}}g=e^{2\psi}g,
 \qquad
 \psi=\frac{n}{2(n-1)}\log q.
\]
The conformal Hessian formula
\[
 \nabla^2_{\widetilde g}u=\nabla^2u-d\psi\otimes du-du\otimes d\psi
 +\langle\nabla\psi,\nabla u\rangle\,g,
\]\eqref{eq:hessian-equality}, and
\eqref{eq:q-u-relation} imply
\begin{equation}\label{eq:conformal-hessian}
 \nabla^2_{\widetilde g}u=\frac{\kappa}{2}\widetilde g,
 \qquad
 |\widetilde\nabla u|^2_{\widetilde g}=\kappa(u+\alpha).
\end{equation}
Define
\[
 s=2\sqrt{\frac{u+\alpha}{\kappa}}.
\]
It follows from \eqref{eq:conformal-hessian} that
\[
 |\widetilde\nabla s|_{\widetilde g}=1,
 \qquad
 \nabla^2_{\widetilde g}s
 =\frac1s\bigl(\widetilde g-ds^2\bigr).
\]
Since $s$ has no critical point and its boundary values are constant, its
gradient flow identifies $\overline\Omega$ with a product
$[s_0,s_1]\times\Sigma$, where $\Sigma=\Gamma_0$ and $s_0<s_1$ are the
values of $s$ on $\Gamma_0$ and $\Gamma_1$; since $\Omega$ is connected,
$\Sigma$ is connected, and so are $\Gamma_0$ and $\Gamma_1$. As
$|\widetilde\nabla s|_{\widetilde g}=1$ and
$\widetilde\nabla_{\widetilde\nabla s}\widetilde\nabla s=0$, in these
coordinates $\widetilde g=ds^2+\widetilde g_s$, where $\widetilde g_s$ denotes
the metric induced on the level set $\{s\}\times\Sigma$, and the last
Hessian identity gives
\[
 \partial_s\widetilde g_s=\frac2s\widetilde g_s
\]
(see~\cite{CheegerColding1996}). Therefore, for a metric $\widetilde h$ on $\Sigma$,
\[
 \widetilde g=ds^2+s^2\widetilde h.
\]
Now set
\[
 r=\frac{n-2}{\kappa}q^{-\frac1{n-1}},
 \qquad
 h=\frac4{(n-2)^2}\widetilde h.
\]
Using \eqref{eq:q-u-relation} and the definition of $s$, a direct
substitution gives
\[
 g=dr^2+r^2h.
\]
Since $q=c_i$ on $\Gamma_i$, the boundary levels are
\[
 r_i=\frac{n-2}{\kappa}c_i^{-\frac1{n-1}}.
\]
Moreover, \eqref{eq:q-u-relation} and the definition of $r$ show that
$u+\alpha=Ar^{2-n}$ for some positive constant $A$. Imposing $u(r_0)=0$ and
$u(r_1)=1$ gives
\[
 u(r)=\frac{r^{2-n}-r_0^{2-n}}{r_1^{2-n}-r_0^{2-n}},
 \qquad
 \alpha=\frac{r_0^{2-n}}{r_1^{2-n}-r_0^{2-n}}.
\]
Finally, the Ricci tensor of the cone satisfies
\[
 \operatorname{Ric}_g(\partial_r,\partial_r)=0,
 \qquad
 \operatorname{Ric}_g|_{T\Sigma}
 =\operatorname{Ric}_h-(n-2)h.
\]
Because $\operatorname{Ric}_g\geq0$, it follows that
$\operatorname{Ric}_h\geq(n-2)h$, completing the proof.
\end{proof}

\section{A Pohozaev-type identity and a rigidity result}\label{sec_pohozaev}

A model for the problems considered here is the Euclidean space, where the
position vector field $X=x$ satisfies $\nabla_YX=Y$ and plays a central role
both in the Pohozaev identity and in the Minkowski formulas. A natural class
of Riemannian manifolds sharing this structure is given by those endowed with
a \emph{closed conformal} vector field, that is, a vector field
$X\in\mathfrak{X}(M)$ such that
\begin{equation}\label{conformal}
  \nabla_Y X=\varphi\, Y
\end{equation}
for all vector fields $Y\in\mathfrak{X}(M)$, where $\varphi$ is a smooth
function called the conformal factor. 

\begin{exemplo}
Besides $\mathbb R^n$, with $X=x$ and
$\varphi\equiv1$, typical examples are the space forms, where $X=\sin r\,\partial_r$
on the sphere and $X=\sinh r\,\partial_r$ on the hyperbolic space, with $r$
the distance to a fixed point, and, more generally, warped products
$I\times_hN$ with metric $dt^2+h(t)^2g_N$, where $X=h(t)\partial_t$ and
$\varphi=h'(t)$; this includes rotationally symmetric manifolds and metric
cones ($h(t)=t$). Conversely, around points where $X\neq0$, a manifold
carrying a closed conformal vector field is locally a warped product of this
form~\cite{montiel}.   
\end{exemplo}
 
Throughout this section, $M$ is endowed with a closed conformal vector field $X$, with
conformal factor $\varphi$.

For the condenser problem in $\mathbb R^n$, Philippin~\cite{Philippin1990}
combined $P$-functions with a Pohozaev-type identity, in the spirit of Weinberger's proof of Serrin's
theorem~\cite{Weinberger1971}. For Serrin-type problems, Pohozaev-type
identities have also been obtained in space forms~\cite{cv}, in model and
warped product manifolds~\cite{Roncoroni2018,FR_2022}, and in manifolds
endowed with a closed conformal vector field~\cite{FAM_2023}, where the role
of the position vector field is played by $X$. We first establish such an
identity for solutions of problem~\eqref{overelect} in the ring-shaped domain
$\Omega$. Here $\Omega_0$, $\Omega_1$, $\Omega$, $\Gamma_i$ and $\eta$ are as in
Section~\ref{sec_maxprin}, and, to simplify the notation, we write
$\nu=\nu_i$ on $\Gamma_i$; thus $\eta=\nu$ on $\Gamma_0$ and $\eta=-\nu$ on
$\Gamma_1$.

\begin{proposicao} \label{pohozaev_prop}
Let $u\in C^{2}(\overline\Omega)$ be a solution of \eqref{overelect}. Then
\begin{align*}
nc_{0}^{2}\int_{\Omega_{0}}\varphi-nc_{1}^{2}\int_{\Omega_{1}}\varphi
={}&(2-n)\left[c_{1}\int_{\Gamma_{1}}\varphi
+\frac12\int_{\Gamma_{1}}\varphi_{\nu}
+\frac12\int_{\Omega}u^{2}\Delta\varphi\right]\\
&+(n-2)\int_{\Omega}\varphi\,u\,\Phi(u)
+2\int_{\Omega}\langle X,\nabla u\rangle\,\Phi(u).
\end{align*}
\end{proposicao}

\begin{proof}
Since $u$ is constant on each $\Gamma_i$, we have $\nabla u=u_\eta\,\eta$ on
$\partial\Omega$, and $|\nabla u|=c_i$ on $\Gamma_i$. Using \eqref{conformal}
and $\Delta u=\Phi(u)$,
\begin{align}
\operatorname{div}\big(\langle X,\nabla u\rangle\nabla u\big)
&=\langle X,\nabla u\rangle\Delta u
+\langle\nabla\langle X,\nabla u\rangle,\nabla u\rangle\nonumber\\
&=\Phi(u)\langle X,\nabla u\rangle+\langle\nabla_{\nabla u}X,\nabla u\rangle
+\langle X,\nabla_{\nabla u}\nabla u\rangle\nonumber\\
&=\Phi(u)\langle X,\nabla u\rangle+\varphi|\nabla u|^{2}
+\tfrac12\langle X,\nabla|\nabla u|^{2}\rangle, \label{div1'}
\end{align}
and
\begin{equation}\label{div2'}
\operatorname{div}\big(|\nabla u|^{2}X\big)
=\langle X,\nabla|\nabla u|^{2}\rangle+n\varphi|\nabla u|^{2}.
\end{equation}
Subtracting $\tfrac12$ of \eqref{div2'} from \eqref{div1'}, we obtain
\begin{equation}\label{div_Y}
\operatorname{div}\Big(\langle X,\nabla u\rangle\nabla u
-\tfrac12|\nabla u|^{2}X\Big)
=\Phi(u)\langle X,\nabla u\rangle-\frac{n-2}{2}\,\varphi|\nabla u|^{2}.
\end{equation}
Integrating over $\Omega$ and using the divergence theorem, we get
\begin{equation}\label{poho1'}
\int_{\partial\Omega}\Big(\langle X,\nabla u\rangle u_{\eta}
-\tfrac12|\nabla u|^{2}\langle X,\eta\rangle\Big)
=\int_{\Omega}\Phi(u)\langle X,\nabla u\rangle
-\frac{n-2}{2}\int_{\Omega}\varphi|\nabla u|^{2}.
\end{equation}
Since $\nabla u=u_\eta\,\eta$ on $\partial\Omega$, the integrand on the left
equals $\tfrac12|\nabla u|^{2}\langle X,\eta\rangle=\tfrac12c_i^{2}
\langle X,\eta\rangle$ on $\Gamma_i$. By the divergence theorem in $\Omega_i$,
and since $\eta=\nu$ on $\Gamma_0$ and $\eta=-\nu$ on $\Gamma_1$,
\[
\int_{\Gamma_0}\langle X,\eta\rangle=n\int_{\Omega_0}\varphi,
\qquad
\int_{\Gamma_1}\langle X,\eta\rangle=-n\int_{\Omega_1}\varphi .
\]
Hence
\begin{equation}\label{poho2'}
\int_{\partial\Omega}\Big(\langle X,\nabla u\rangle u_{\eta}
-\tfrac12|\nabla u|^{2}\langle X,\eta\rangle\Big)
=\frac n2\,c_{0}^{2}\int_{\Omega_{0}}\varphi
-\frac n2\,c_{1}^{2}\int_{\Omega_{1}}\varphi .
\end{equation}

On the other hand,
\[
\operatorname{div}\Big(\varphi\,u\nabla u-\tfrac{u^{2}}{2}\nabla\varphi\Big)
=\varphi\,u\,\Phi(u)+\varphi|\nabla u|^{2}-\tfrac{u^{2}}{2}\Delta\varphi ,
\]
so integrating over $\Omega$ gives
\[
\int_{\Omega}\varphi|\nabla u|^{2}
=\int_{\partial\Omega}\Big(\varphi\,u\,u_{\eta}-\tfrac12u^{2}\varphi_{\eta}\Big)
+\frac12\int_{\Omega}u^{2}\Delta\varphi-\int_{\Omega}\varphi\,u\,\Phi(u).
\]
The integral over $\Gamma_0$ vanishes because $u=0$ there. On $\Gamma_1$ we
have $u=1$, $u_\eta=-u_\nu=c_1$ and $\varphi_\eta=-\varphi_\nu$. Therefore
\begin{equation}\label{poho3'}
\int_{\Omega}\varphi|\nabla u|^{2}
=c_{1}\int_{\Gamma_{1}}\varphi+\frac12\int_{\Gamma_{1}}\varphi_{\nu}
+\frac12\int_{\Omega}u^{2}\Delta\varphi-\int_{\Omega}\varphi\,u\,\Phi(u).
\end{equation}
Multiplying \eqref{poho1'} by $2$, using \eqref{poho2'}, and substituting
\eqref{poho3'}, we obtain the claimed identity.
\end{proof}
For closed conformal vector fields, a straightforward computation gives
$R(Y,Z)X=Y(\varphi)Z-Z(\varphi)Y$, and, taking the trace in $Y$,
\begin{equation}\label{ricci_closedconf}
\operatorname{Ric}(X)=-(n-1)\nabla\varphi,
\end{equation}
see, for example, \cite[Lemma~2]{FAM_2023}. Using \eqref{ricci_closedconf}
in the integration by parts that leads to \eqref{poho3'}, we obtain the
following variant, in which the terms involving $\varphi_\nu$ and
$\Delta\varphi$ are replaced by a Ricci term.
\begin{corolario}\label{cor_poho_ric}
Let $u$ be a solution of \eqref{overelect}. Then
\begin{align*}
nc_{0}^{2}\int_{\Omega_{0}}\varphi-nc_{1}^{2}\int_{\Omega_{1}}\varphi
={}&(2-n)\left[c_{1}\int_{\Gamma_{1}}\varphi
+\frac{1}{n-1}\int_{\Omega}u\operatorname{Ric}(X,\nabla u)\right]\\
&+(n-2)\int_{\Omega}\varphi\,u\,\Phi(u)
+2\int_{\Omega}\langle X,\nabla u\rangle\,\Phi(u).
\end{align*}
\end{corolario}
\begin{proof}
Instead of the integration by parts used for \eqref{poho3'}, we start from
\[
\varphi|\nabla u|^{2}=\operatorname{div}(\varphi\,u\nabla u)-\varphi\,u\,\Delta u
-u\langle\nabla\varphi,\nabla u\rangle .
\]
By \eqref{ricci_closedconf},
$-\langle\nabla\varphi,\nabla u\rangle=\frac{1}{n-1}\operatorname{Ric}(X,\nabla u)$.
Integrating over $\Omega$ and using $\Delta u=\Phi(u)$, we get
\begin{align}
\int_{\Omega}\varphi|\nabla u|^{2}
&=\int_{\partial\Omega}\varphi\,u\,u_{\eta}
-\int_{\Omega}u\langle\nabla\varphi,\nabla u\rangle
-\int_{\Omega}\varphi\,u\,\Phi(u)\nonumber\\
&=c_{1}\int_{\Gamma_{1}}\varphi
+\frac{1}{n-1}\int_{\Omega}u\operatorname{Ric}(X,\nabla u)
-\int_{\Omega}\varphi\,u\,\Phi(u), \label{poho4'}
\end{align}
where, in the boundary term, we used that $u=0$ on $\Gamma_0$, and that $u=1$
and $u_\eta=-u_\nu=c_1$ on $\Gamma_1$. Multiplying \eqref{poho1'} by $2$, using
\eqref{poho2'}, and substituting \eqref{poho4'} for the term
$\int_\Omega\varphi|\nabla u|^2$, we obtain the claimed identity.
\end{proof}

The case $n=2$ is particularly interesting, since the factors $(2-n)$ and
$(n-2)$ in Proposition~\ref{pohozaev_prop} vanish.

\begin{corolario}\label{cor_poho_n2}
Let $u$ be a solution of \eqref{overelect} and assume $n=2$. Then
\begin{equation}\label{poho_elec2}
c_{0}^{2}\int_{\Omega_{0}}\varphi-c_{1}^{2}\int_{\Omega_{1}}\varphi
=\int_{\Omega}\langle X,\nabla u\rangle\,\Phi(u).
\end{equation}
In particular, if $\Phi\equiv0$, then
$c_{0}^{2}\int_{\Omega_{0}}\varphi=c_{1}^{2}\int_{\Omega_{1}}\varphi$.
\end{corolario}

\subsection{\texorpdfstring{The harmonic case}{The harmonic case}}
From now on, we discuss some consequences of the Pohozaev identity in the harmonic case, where $\Phi\equiv0$, that is,
\begin{equation}\label{overelect_harm}
\begin{cases}
\Delta u=0 & \text{in } \Omega,\\
u=0 & \text{on } \Gamma_0,\\
u=1 & \text{on } \Gamma_1,\\
\dfrac{\partial u}{\partial\nu}=-c_i & \text{on } \Gamma_i,\quad i=0,1,
\end{cases}
\end{equation}
We then obtain the
following result.

\begin{corolario}[Pohozaev identity for the harmonic problem]\label{harm_case}
Let $u$ solve \eqref{overelect_harm}. Then
\begin{equation}\label{poho_elec}
nc_{0}^{2}\int_{\Omega_{0}}\varphi-nc_{1}^{2}\int_{\Omega_{1}}\varphi
=(2-n)\left[c_{1}\int_{\Gamma_{1}}\varphi
+\frac12\int_{\Gamma_{1}}\varphi_{\nu}
+\frac12\int_{\Omega}u^{2}\Delta\varphi\right].
\end{equation}
\end{corolario}
\begin{proof}
Set $\Phi\equiv0$ in Proposition~\ref{pohozaev_prop}.
\end{proof}

Before proving our rigidity result, we recall the Minkowski formula for manifolds endowed with a closed conformal vector field. Here, $H$ denotes the normalized mean curvature of a hypersurface
$\Gamma\subset M$ with respect to a chosen unit normal $\nu$, namely
$H=\frac{1}{n-1}\,\widetilde{\operatorname{div}}\,\nu$, where
$\widetilde{\operatorname{div}}$ is the divergence operator of $\Gamma$.

\begin{lema}\label{mink}
Let $\Omega_i\subset M$ be a bounded domain with smooth boundary
$\Gamma_i=\partial\Omega_i$, and let $\nu$ be the outward unit normal to
$\Omega_i$. Then
\begin{equation}\label{mink_formula}
\int_{\Gamma_i}\varphi=\int_{\Gamma_i}H\langle X,\nu\rangle .
\end{equation}
Moreover, assume that $\Gamma_i$ is strictly star-shaped with respect to $X$,
that is, $\langle X,\nu\rangle>0$ on $\Gamma_i$, and let $\kappa\in\mathbb R$.
\begin{enumerate}
\item If $H\le\kappa$ on $\Gamma_i$, then
$\displaystyle\int_{\Gamma_i}\varphi\le n\kappa\int_{\Omega_i}\varphi$.
\item If $H\ge\kappa$ on $\Gamma_i$, then
$\displaystyle\int_{\Gamma_i}\varphi\ge n\kappa\int_{\Omega_i}\varphi$.
\end{enumerate}
In both cases, equality holds if and only if $H\equiv\kappa$.
\end{lema}
\begin{proof}
Let $X^T=X-\langle X,\nu\rangle\nu$ be the tangential component of $X$ along
$\Gamma_i$. Since $\nabla_YX=\varphi Y$, for an orthonormal frame
$e_1,\dots,e_{n-1}$ of $T\Gamma_i$ we have
$\widetilde{\operatorname{div}}X=\sum_a\langle\nabla_{e_a}X,e_a\rangle
=(n-1)\varphi$. On the other hand,
$\widetilde{\operatorname{div}}X=\widetilde{\operatorname{div}}X^T
+\langle X,\nu\rangle\,\widetilde{\operatorname{div}}\,\nu$, so that
\[
(n-1)\varphi=\widetilde{\operatorname{div}}X^T+(n-1)H\langle X,\nu\rangle .
\]
Integrating over the closed hypersurface $\Gamma_i$ and applying the divergence
theorem on $\Gamma_i$, we get \eqref{mink_formula}. If $H\le\kappa$, then, since $\langle X,\nu\rangle>0$,
\[
\int_{\Gamma_i}\varphi\le\kappa\int_{\Gamma_i}\langle X,\nu\rangle
=\kappa\int_{\Omega_i}\operatorname{div}X=n\kappa\int_{\Omega_i}\varphi ,
\]
where we used the divergence theorem in $\Omega_i$ and
$\operatorname{div}X=n\varphi$. The case $H\ge\kappa$ is analogous, and
equality forces $(\kappa-H)\langle X,\nu\rangle\equiv0$, hence $H\equiv\kappa$.
\end{proof}

We now state our main rigidity result. Its proof combines the Minkowski
formula \eqref{mink_formula} with the Pohozaev-type identity \eqref{div_Y}
and the maximum principle of Theorem~\ref{rigidity1}, under an integral
condition comparing the averages of the conformal factor on $\Gamma_0$ and
$\Gamma_1$.

\begin{teorema}\label{rigidity2}
Let $(M^n,g)$, $n\ge3$, be a Riemannian manifold with $\operatorname{Ric}\ge0$,
endowed with a closed conformal vector field $X$ with conformal factor
$\varphi$. Let $\Omega_1\Subset\Omega_0\Subset M$ be smooth domains such that
$\Omega=\Omega_0\setminus\overline\Omega_1$ is connected, and let
$u\in C^{2}(\overline\Omega)$ be a solution of \eqref{overelect_harm} with
$c_1>c_0>0$. Write $\Gamma_i=\partial\Omega_i$, and let $\nu_i$ be the unit
normal pointing outward from $\Omega_i$. Assume that
$\langle X,\nu_i\rangle>0$ on $\Gamma_i$, $i=0,1$, and that
\begin{equation}\label{cond2_phi}
\frac{1}{|\Gamma_1|}\int_{\Gamma_1}\varphi\,dA
\le
\frac{1}{|\Gamma_0|}\int_{\Gamma_0}\varphi\,dA.
\end{equation}
Then there exists a closed connected Riemannian manifold
$(\Sigma^{n-1},h)$ such that
\[
 (\overline\Omega,g)\cong
 \bigl([r_1,r_0]\times\Sigma,\,dr^2+r^2h\bigr),
 \qquad
 \operatorname{Ric}_h\ge(n-2)h,
\]
where
\[
 \kappa=c_1^{\frac{n-2}{n-1}}-c_0^{\frac{n-2}{n-1}}>0,
 \qquad
 r_i=\frac{n-2}{\kappa}c_i^{-\frac1{n-1}}.
\]
Under this identification, $\Gamma_i=\{r_i\}\times\Sigma$ and
\[
 u(r)=\frac{r^{2-n}-r_0^{2-n}}{r_1^{2-n}-r_0^{2-n}}.
\]
Moreover, $\varphi\equiv\lambda>0$ on $\overline\Omega$.
\end{teorema}


\begin{observacao}[Equivalent integral condition]\label{rem_cond2}
Recall that $\eta=\nu_0$ on $\Gamma_0$ and $\eta=-\nu_1$ on $\Gamma_1$.
Integrating $\Delta u=0$ gives
$c_0|\Gamma_0|=c_1|\Gamma_1|=:C>0$, and Green's formula yields
\begin{align*}
\int_\Omega\langle\nabla\varphi,\nabla u\rangle\,dV
&=c_1\int_{\Gamma_1}\varphi\,dA-c_0\int_{\Gamma_0}\varphi\,dA\\
&=C\left(
\frac{1}{|\Gamma_1|}\int_{\Gamma_1}\varphi\,dA
-\frac{1}{|\Gamma_0|}\int_{\Gamma_0}\varphi\,dA\right).
\end{align*}
Hence \eqref{cond2_phi} is equivalent to
$\int_\Omega\langle\nabla\varphi,\nabla u\rangle\,dV\le0$.
\end{observacao}

\begin{proof}[Proof of Theorem~\ref{rigidity2}]
By the maximum principle, $0<u<1$ in $\Omega$. We use the notation
$\eta$ and $C=c_0|\Gamma_0|=c_1|\Gamma_1|$ from Remark~\ref{rem_cond2}.
Since the boundaries and the Dirichlet data are smooth, elliptic regularity
gives $u\in C^\infty(\overline\Omega)$.

We first prove that $\varphi$ is constant on $\Omega$. The closed conformal
identity gives
\[
 R(Y,Z)X=Y(\varphi)Z-Z(\varphi)Y.
\]
Since $\langle R(Y,X)X,X\rangle=0$, at points where $X\ne0$ we have
\[
 |X|^2Y(\varphi)=X(\varphi)\langle Y,X\rangle.
\]
Combining this with \eqref{ricci_closedconf}, we obtain
\[
 \nabla\varphi=-aX,
 \qquad
 a=\frac{\operatorname{Ric}(X,X)}{(n-1)|X|^2}\ge0.
\]
At zeros of $X$, equation~\eqref{ricci_closedconf} gives
$\nabla\varphi=0$. Extend $a$ by zero there. Then $a$ is a bounded
nonnegative coefficient on $\overline\Omega$, and
$\nabla\varphi=-aX$ remains valid everywhere.

Let $w=\langle X,\nabla u\rangle$. Differentiating and using
$\Delta u=0$ and $\nabla X=\varphi\,\mathrm{Id}$ gives
\[
 \Delta w
 =\langle\nabla\varphi,\nabla u\rangle
   +\operatorname{Ric}(X,\nabla u)
 =-(n-2)\langle\nabla\varphi,\nabla u\rangle
 =(n-2)aw.
\]
On $\Gamma_i$,
$w=-c_i\langle X,\nu_i\rangle<0$. The maximum principle for
$\Delta-(n-2)a$, whose zeroth-order coefficient is bounded and nonpositive,
therefore gives $w<0$ in $\Omega$. Consequently,
\[
 \langle\nabla\varphi,\nabla u\rangle=-aw\ge0.
\]
Condition~\eqref{cond2_phi} and Remark~\ref{rem_cond2} now imply that this
nonnegative function vanishes identically. Since $w<0$, we obtain $a=0$
and hence $\nabla\varphi=0$. Thus
\[
 \varphi\equiv\lambda\quad\text{on }\overline\Omega.
\]

Let $p=\frac{2(n-1)}{n-2}$, let $\alpha$ be given by \eqref{defalpha}, set $v=u+\alpha>0$, and define
\[
 P=v^{-p}|\nabla u|^2,
 \qquad
 T=\nabla^2u-\frac{n}{(n-2)v}\,du\otimes du
       +\frac{|\nabla u|^2}{(n-2)v}\,g.
\]
By \eqref{bochner_P} with $k=0$,
\begin{equation}\label{harmonic_P}
 \Delta P+\frac2v\langle\nabla u,\nabla P\rangle
 =\frac2{v^p}\bigl(|T|^2+
       \operatorname{Ric}(\nabla u,\nabla u)\bigr)\ge0.
\end{equation}
This identity holds throughout $\Omega$, including at critical points of $u$.
By the choice of $\alpha$,
\[
 P|_{\Gamma_0}=\frac{c_0^2}{\alpha^p}
 =\frac{c_1^2}{(1+\alpha)^p}=P|_{\Gamma_1}=:M_0>0.
\]
By the maximum principle, $P\le M_0$ in $\Omega$. Suppose that $P$ is nonconstant. The strong maximum
principle and Hopf's lemma yield $P<M_0$ in $\Omega$ and
$P_\eta>0$ on $\partial\Omega$.

Let $H_i$ denote the normalized mean curvature of $\Gamma_i$ with respect
to $\nu_i$, and set
\[
 \kappa_0=\frac{c_0}{(n-2)\alpha},
 \qquad
 \kappa_1=\frac{c_1}{(n-2)(1+\alpha)}.
\]
Since $u$ is constant on $\Gamma_i$, harmonicity gives
$\nabla^2u(\nu_i,\nu_i)=(n-1)c_iH_i$. Differentiating $P$ normally yields
\begin{equation}\label{normal_der}
 P_{\nu_i}=2(n-1)c_i^2(u+\alpha)^{-p}(\kappa_i-H_i)
 \quad\text{on }\Gamma_i.
\end{equation}
The signs of $P_\eta$ therefore imply
\[
 H_0<\kappa_0\quad\text{on }\Gamma_0,
 \qquad
 H_1>\kappa_1\quad\text{on }\Gamma_1.
\]

Write $s_i=\langle X,\nu_i\rangle>0$ and
$S_i=\int_{\Gamma_i}s_i\,dA$. The Minkowski formula \eqref{mink_formula} gives
\[
 \int_{\Gamma_i}H_i s_i\,dA=\lambda|\Gamma_i|.
\]
Moreover, the vector field
\[
 Y=\langle X,\nabla u\rangle\nabla u-\frac12|\nabla u|^2X
\]
satisfies
$\operatorname{div}Y=\frac{2-n}{2}\lambda|\nabla u|^2$ by \eqref{div_Y}.
Using $\int_\Omega|\nabla u|^2\,dV=c_1|\Gamma_1|=C$ (integrate
$\operatorname{div}(u\nabla u)=|\nabla u|^2$) and integrating,
we obtain
\[
 c_0^2S_0-c_1^2S_1=-(n-2)\lambda C.
\]
Consequently,
\begin{align*}
0
&=\frac{c_0^2S_0-c_1^2S_1}{n-2}+\lambda C\\
&=\alpha c_0\int_{\Gamma_0}(\kappa_0-H_0)s_0\,dA
 +(1+\alpha)c_1\int_{\Gamma_1}(H_1-\kappa_1)s_1\,dA
 >0,
\end{align*}
a contradiction. Hence $P\equiv M_0>0$ on $\overline\Omega$.
In particular, $|\nabla u|>0$. Equation~\eqref{normal_der} gives
$H_0=\kappa_0>0$, and the Minkowski formula implies
\[
 \lambda|\Gamma_0|
 =\kappa_0\int_{\Gamma_0}s_0\,dA>0.
\]
Thus $\lambda>0$.

It remains to identify the annular metric. We apply
Theorem~\ref{thm:annular-rigidity} with $k=0$: all its hypotheses hold, and
$P$, being constant, attains its maximum at every interior point. Its
conclusion is exactly the cone description, the radii, and the radial
expression for $u$ asserted here.
\end{proof}

\begin{observacao}[Consequences of the cone description]\label{rem_P}

Set $p=\frac{2(n-1)}{n-2}$ and let $\alpha$ be given by \eqref{defalpha},
so that
\[
\alpha=\frac{1}{(c_1/c_0)^{\frac{n-2}{n-1}}-1}
=\frac{r_0^{2-n}}{r_1^{2-n}-r_0^{2-n}}>0.
\]
The proof shows that $P=|\nabla u|^{2}(u+\alpha)^{-p}$ is constant, so
\[
|\nabla u|=c_0\left(\frac{u+\alpha}{\alpha}\right)^{\frac{n-1}{n-2}}>0.
\]
Equivalently, $\rho=(u+\alpha)^{-\frac1{n-2}}$, which is a constant
multiple of the radial coordinate $r$, satisfies
$|\nabla\rho|\equiv\frac{c_0}{(n-2)\alpha^{(n-1)/(n-2)}}$.
Furthermore,
\[
\nabla^2u=\frac{n\,du\otimes du-|\nabla u|^2g}{(n-2)(u+\alpha)},
\qquad
\operatorname{Ric}(\nabla u,\nabla u)=0.
\]
Every level hypersurface of $u$ is therefore totally umbilic.
\end{observacao}

In Theorem~\ref{rigidity2}, the radial coordinate $r$ is a function of $u$,
and its construction does not involve the vector field $X$. The next result
shows that, except in the Euclidean case, the two structures agree:
$r=|X|/\lambda$, so that the cone is centered at the zero of $X$ and
$\Gamma_0$, $\Gamma_1$ are level sets of $|X|$.

\begin{proposicao}\label{prop_position}
Under the assumptions of Theorem~\ref{rigidity2}, let $\lambda>0$ and the
radial coordinate $r$ be as in its conclusion. Then one of the following
holds:
\begin{enumerate}
\item[(a)] $X=\lambda r\,\partial_r$ on $\overline\Omega$; in particular
$|X|=\lambda r$, the boundary components $\Gamma_i$ are level sets of $|X|$,
and $X=|X|\,\nu_i$ on $\Gamma_i$;
\item[(b)] $(\Sigma,h)$ is the unit round sphere, so that $\overline\Omega$ is
isometric to the Euclidean annulus $\{r_1\le|x|\le r_0\}\subset\mathbb R^n$.
\end{enumerate}
\end{proposicao}

\begin{proof}
Since $\nabla X=\lambda\,\mathrm{Id}$ on $\overline\Omega$, the function
$f=|X|^2/(2\lambda)$ satisfies $\nabla f=X$ and $\nabla^2f=\lambda g$. On the
other hand, for the cone metric $g=dr^2+r^2h$ we have
$\nabla^2(\frac12r^2)=g$ and $\nabla^2r=\frac1r(g-dr\otimes dr)$
(see~\cite[Proposition~4.3.1]{Petersen2016}). Hence
$z=f-\frac\lambda2r^2$ satisfies $\nabla^2z=0$, that is, $\nabla z$ is
parallel on $\overline\Omega$.

Since $\nabla_{\partial_r}\partial_r=0$, the curves $r\mapsto(r,y)$ are unit
speed geodesics~\cite[Corollary~3.2.10]{Petersen2016}, and, as $\nabla z$ is
parallel, the function $\partial_rz=\langle\nabla z,\partial_r\rangle$ is
constant along them; hence $z=r\,a(y)+b(y)$ for some functions $a,b$ on
$\Sigma$. The level set $\{r\}\times\Sigma$ has induced metric $r^2h$, whose
Levi-Civita connection is that of $h$, and second fundamental form
$\nabla^2r|_{T\Sigma}=r\,h$~\cite[Proposition~3.2.1]{Petersen2016}. Hence,
for $V,W$ tangent to it, a direct computation gives
\[
0=\nabla^2z(V,W)=\nabla_h^2z(V,W)+r\,h(V,W)\,\partial_rz
=r\big(\nabla_h^2a+a\,h\big)(V,W)+\nabla_h^2b(V,W).
\]
As this holds for every $r\in[r_1,r_0]$, we get $\nabla_h^2a=-a\,h$ and
$\nabla_h^2b=0$ on $\Sigma$; since $\Sigma$ is closed, $b$ is constant.

If $a\equiv0$, then $z$ is constant, so $X=\nabla f=\lambda r\,\partial_r$;
since $\partial_r=\nu_i$ on $\Gamma_i=\{r=r_i\}$, this is (a). If
$a\not\equiv0$, then $a$ is a nonconstant solution of $\nabla_h^2a=-a\,h$ on
the closed manifold $\Sigma$, of dimension $n-1\ge2$, and Obata's
theorem~\cite{Obata1962} shows that $(\Sigma,h)$ is the unit round sphere;
then $dr^2+r^2h$ is the Euclidean metric in polar coordinates, which is (b).
\end{proof}


\begin{exemplo}[Euclidean space]\label{ex_euclid}
Let $M=\mathbb R^n$ and $X=x$, so $\varphi\equiv1$ and
\eqref{cond2_phi} holds with equality. Theorem~\ref{rigidity2} applies to
the radial harmonic function
\[
 u(r)=\frac{r^{2-n}-r_0^{2-n}}{r_1^{2-n}-r_0^{2-n}}
\]
on a spherical annulus centered at the origin. In this example,
$(\Sigma,h)=(\mathbb S^{n-1},g_{\mathbb S^{n-1}})$.
Conversely, let $u$ be a solution of \eqref{overelect_harm} in a domain
$\Omega\subset\mathbb R^n$ such that $\Gamma_0$ and $\Gamma_1$ are strictly
star-shaped with respect to some point $p$, and apply
Theorem~\ref{rigidity2} with $X=x-p$. Since $\overline\Omega$
is flat, the cone in its conclusion is flat, i.e.\ $(\Sigma,h)$ has constant
sectional curvature one. Lifting the isometry to the universal covering of
the open cone region, which is a round annulus of $\mathbb R^n$ because
$n\ge3$, we obtain a local isometry between connected open subsets of
$\mathbb R^n$, hence the restriction of a rigid motion. Therefore
$\Sigma=\mathbb S^{n-1}$, and $\Gamma_0$, $\Gamma_1$ are concentric spheres.
Thus, for domains which are star-shaped with respect to a point,
Theorem~\ref{rigidity2} recovers the Euclidean symmetry result for condensers
(compare with~\cite{Philippin1990,Alessandrini1992}).
\end{exemplo}

\begin{observacao}[The integral condition cannot be dropped]\label{rem_sphere}
Let $M=\mathbb S^n_+$ be the open round hemisphere and
$X=\sin r\,\partial_r$, so $\varphi=\cos r$ and
$\operatorname{Ric}=(n-1)g>0$. Take
$\Omega=\{r_1<r<r_0\}$, where $0<r_1<r_0<\pi/2$, and let $u=u(r)$ be
harmonic with $u(r_1)=1$, $u(r_0)=0$, and $u'<0$.
Then $|\nabla u|$ is constant on each boundary component, and
$\langle X,\nu_i\rangle=\sin r_i>0$. Moreover, $\Delta u=0$ gives
$(\sin^{n-1}r\,u')'=0$, so $|u'|=C\sin^{1-n}r$ for some constant $C>0$; hence
$c_1>c_0$. However,
\[
 \frac{1}{|\Gamma_1|}\int_{\Gamma_1}\varphi\,dA=\cos r_1
 >\cos r_0=\frac{1}{|\Gamma_0|}\int_{\Gamma_0}\varphi\,dA,
\]
so \eqref{cond2_phi} fails. The annulus is not a metric cone, consistently
with $\operatorname{Ric}(\nabla u,\nabla u)=(n-1)|\nabla u|^2>0$.
\end{observacao}

\begin{observacao}[Rotationally symmetric models]\label{rem_rot}
Let
\[
 g=dt^2+h(t)^2g_{\mathbb S^{n-1}},\qquad h(0)=0,\quad h'(0)=1,
\]
be a smooth rotationally symmetric metric with a pole at $t=0$.
Let $X=h\partial_t$ and $\varphi=h'$.
Since $\operatorname{Ric}(\partial_t,\partial_t)=-(n-1)h''/h$,
nonnegative Ricci curvature implies $h''\le0$.
For a radial solution on $\{t_1<t<t_0\}$, condition~\eqref{cond2_phi}
reads $h'(t_1)\le h'(t_0)$ and hence forces $h''=0$ on $[t_1,t_0]$.
Thus $h(t)=\mu t+b$ on the annulus, with $\mu\le1$. Moreover, $\Delta u=0$
gives $(h^{n-1}u')'=0$, so $|u'|=Ch^{1-n}$ for some constant $C>0$; since
$c_1>c_0$, we get $h(t_1)<h(t_0)$, and hence $\mu>0$.
After translating $r=t+b/\mu$, the annular metric is
\[
 g=dr^2+\mu^2r^2g_{\mathbb S^{n-1}}.
\]
Its tangential sectional curvatures are
$(1-\mu^2)/(\mu^2r^2)$, so it is Euclidean precisely when $\mu=1$.
In general, Theorem~\ref{rigidity2} forces $\varphi$ to be constant on the
annulus, while it may vary inside $\Omega_1$ or elsewhere in $M$.
\end{observacao}

\begin{corolario}[Rotationally symmetric models]\label{cor_rot}
Let $n\ge3$ and let $g$, $X=h\partial_t$ be as in Remark~\ref{rem_rot}, with
$\operatorname{Ric}\ge0$ on $M$. Assume that $h'\equiv\mu$ on an interval
$J$, for some $0<\mu<1$. Let $u$ be a solution of \eqref{overelect_harm} with
$\overline\Omega\subset\{t\in J\}$ and $\langle X,\nu_i\rangle>0$ on
$\Gamma_i$, $i=0,1$. Then $\Gamma_i=\{t=t_i\}$ for some $t_1<t_0$ in $J$, and
$u$ is radial.
\end{corolario}

\begin{proof}
On $\overline\Omega$ we have $\varphi=h'\equiv\mu$, so \eqref{cond2_phi} holds
with equality and Theorem~\ref{rigidity2} applies, with $\lambda=\mu$. On
$\{t\in J\}$ the metric is $dt^2+(\mu t+b)^2g_{\mathbb S^{n-1}}$, whose
tangential sectional curvatures $(1-\mu^2)/(\mu t+b)^2$ do not vanish; hence
$\overline\Omega$ is not flat, and case (a) of
Proposition~\ref{prop_position} holds. Since $|X|=h(t)=\mu t+b$, we get
$\Gamma_i\subset\{t=t_i\}$ with $\mu t_i+b=\mu r_i$. As $\Gamma_i$ is a closed
hypersurface contained in the connected closed hypersurface $\{t=t_i\}$, it
is open and closed in it, so $\Gamma_i=\{t=t_i\}$. Finally, $u$ is a function
of $r$, hence of $t$.
\end{proof}

Smooth examples are obtained by taking $h$ concave with $h(t)=t$ near $0$ and
$h'\equiv\mu$ for $t\ge t_*$: in the region $\{t>t_*\}$ the only solutions of
\eqref{overelect_harm} with strictly star-shaped boundary are the radial
ones, although $M$ is not Euclidean there.

\begin{corolario}\label{cor_ricciflat}
Assume the hypotheses of Theorem~\ref{rigidity2} except for
\eqref{cond2_phi}, and suppose that $\operatorname{Ric}\equiv0$ on $M$.
Then \eqref{cond2_phi} holds automatically, and the conclusions of
Theorem~\ref{rigidity2} follow.
\end{corolario}
\begin{proof}
Equation~\eqref{ricci_closedconf} gives $\nabla\varphi=0$, so $\varphi$
is constant on the connected component containing $\overline\Omega_0$.
The two boundary averages in \eqref{cond2_phi} are therefore equal.
\end{proof}

\section{The two-dimensional case}\label{sec_n2}

In this section, we discuss the particular features of our results in
dimension $n=2$. Throughout this section $(M^2,g)$ is a surface and $K$
denotes its Gaussian curvature, a smooth function on $M$; recall that every
surface satisfies $\operatorname{Ric}=K\,g$, so that the lower bound
$\operatorname{Ric}\ge(n-1)k\,g$ of Theorem~\ref{rigidity1} reads $K\ge k$.
Moreover, since $\frac{n}{2(n-1)}=1$ when $n=2$, condition \eqref{condf} reads
$ff''-(f')^2\le0$, that is, since $f$ is positive, $(\log f)''\leq 0$.

\begin{observacao}[An exact identity in dimension two]\label{rem_exact_n2}
Let $n=2$, $\Delta u=\Phi(u)$ and $P=|\nabla u|^2/f(u)$. At points where
$\nabla u\neq0$, we use the orthonormal frame $e_1=\nabla u/|\nabla u|$,
$e_2\perp e_1$, and, as in the proof of Theorem~\ref{rigidity1}, write
$u_i=\langle\nabla u,e_i\rangle$ and $u_{ij}=\nabla^2u(e_i,e_j)$. Thus
$u_1=|\nabla u|$, $u_2=0$ and $u_{11}+u_{22}=\Phi(u)$; in the notation of
that proof, $A=|\nabla u|^2u_{11}$ and $Q=|\nabla u|^2(u_{11}^2+u_{12}^2)$.
The Bochner formula gives
\[
\frac12\Delta|\nabla u|^2
=|\nabla^2u|^2+(\Phi'+K)|\nabla u|^2.
\]
Since $\nabla_{e_k}|\nabla u|^2=2u_iu_{ik}=2|\nabla u|\,u_{1k}$, we have
\[
|\nabla^2u|^2=u_{11}^2+2u_{12}^2+u_{22}^2,
\qquad
\big|\nabla|\nabla u|^2\big|^2
=4|\nabla u|^2\big(u_{11}^2+u_{12}^2\big),
\]
and therefore
\[
\Delta\log|\nabla u|^2
=2K+2\Phi'
+\frac{2}{|\nabla u|^2}\big(u_{22}^2-u_{11}^2\big)
=2K+2\Phi'
+\frac{2\Phi}{|\nabla u|^2}\,(\Phi-2u_{11}).
\]
Using $\langle\nabla\log|\nabla u|^2,\nabla u\rangle=2u_{11}$,
\[
\Delta\log f(u)=(\log f)''|\nabla u|^2+(\log f)'\Phi
\qquad\text{and}\qquad
\nabla\log P=\nabla\log|\nabla u|^2-(\log f)'\nabla u,
\]
we obtain
\begin{equation}\label{exact_n2}
\Delta\log P+\frac{2\Phi}{|\nabla u|^2}
\langle\nabla\log P,\nabla u\rangle
=-(\log f)''|\nabla u|^2
+\big(2\Phi'-3(\log f)'\Phi+2K\big)
+\frac{2\Phi^2}{|\nabla u|^2}.
\end{equation}
The drift in the left-hand side is the field $W$ in \eqref{defW} with $n=2$,
and the first two terms on the right-hand side are nonnegative under
\eqref{condf} and \eqref{condphi} with $n=2$, since $K\ge k$. Thus, in
dimension two, the maximum principle of Theorem~\ref{rigidity1} follows from
the identity \eqref{exact_n2}, because
\[
\Delta P+\langle W,\nabla P\rangle
=P\big(\Delta\log P+\langle W,\nabla\log P\rangle\big)
+\frac{|\nabla P|^2}{P}.
\]
Moreover, the last term in \eqref{exact_n2}, which is discarded in the proof
of Theorem~\ref{rigidity1}, shows directly that if $P$ is constant then
$\Phi(u)\equiv0$; compare with the equality case in
Theorem~\ref{rigidity1}.
\end{observacao}

\begin{observacao}[The condition of Payne--Philippin]\label{rem_PP}
As observed above, for $n=2$ condition \eqref{condf} is the
log-concavity of $f$, which is the condition of Payne and
Philippin~\cite{P.P.1}. In the harmonic case $\Phi\equiv0$, \eqref{exact_n2}
reduces to
\[
\Delta\log P=2K-(\log f)''(u)\,|\nabla u|^2
\]
at the points where $\nabla u\neq0$; in particular
$\Delta\log|\nabla u|^2=2K$ there (this identity was recently used,
together with the Gauss--Bonnet formula, in~\cite{ChenWu2025} for a
Steklov-type overdetermined problem of Payne and Philippin). Hence $\log P$
is subharmonic when $K\ge0$ and $f$ is log-concave and, under these
assumptions, harmonic if and only if $K\equiv0$ and $(\log f)''\equiv0$
on $u(\{\nabla u\neq0\})$, i.e., $f=Ce^{\beta u}$ there.
\end{observacao}

For $\ell>0$, we denote by $\mathcal C_\ell$ the flat cone of total angle
$\ell$, that is,
\[
\mathcal C_\ell=\big((0,\infty)\times\mathbb R/\ell\mathbb Z,\,dr^2+r^2dt^2\big),
\]
where $\mathbb R/\ell\mathbb Z$ is the circle of length $\ell$, parametrized
by arc length $t$. The circle $\{r=\rho\}$ has length $\rho\ell$ and geodesic
curvature $1/\rho$. For $\ell=2\pi$, $\mathcal C_\ell$ is the punctured
Euclidean plane in polar coordinates; for $\ell<2\pi$, it is obtained by
removing a sector of angle $2\pi-\ell$ from the plane and gluing its edges,
so that it is flat but the metric does not extend smoothly to the vertex
$r=0$.

The following result is the two-dimensional counterpart of
Theorem~\ref{thm:annular-rigidity}; see Remark~\ref{rem_k_n2} for the
non-harmonic case.

\begin{teorema}\label{thm:annular-rigidity-n2}
Let $(M^2,g)$ be a surface with Gaussian curvature $K\geq0$,
and let $\Omega_1\Subset\Omega_0\Subset M$ be smooth domains such that
$\Omega=\Omega_0\setminus\overline\Omega_1$ is connected. Suppose that, for
some constants $c_1>c_0>0$, there is a function
$u\in C^3(\Omega)\cap C^2(\overline\Omega)$ such that
\[
\Delta u=0\qquad\text{in }\Omega,
\]
and
\[
\begin{aligned}
u=0,\qquad &u_{\nu_0}=-c_0 &&\text{on }\Gamma_0,\\
u=1,\qquad &u_{\nu_1}=-c_1 &&\text{on }\Gamma_1.
\end{aligned}
\]
Set
\[
\beta=2\log\frac{c_1}{c_0}>0
\qquad\text{and}\qquad
P=|\nabla u|^2e^{-\beta u}.
\]
If $P$ attains its maximum at an interior point of $\Omega$, then $K\equiv0$
in $\Omega$, $|\nabla u|=c_0(c_1/c_0)^u$, $\Gamma_0$ and $\Gamma_1$ are
connected, and $(\overline\Omega,g)$ is isometric to the annular region
$\{r_1\le r\le r_0\}$ of $\mathcal C_\ell$, where
\[
r_i=\frac{1}{c_i\log(c_1/c_0)},
\qquad
\ell=\frac{|\Gamma_0|}{r_0}=\frac{|\Gamma_1|}{r_1}
=c_0|\Gamma_0|\log\frac{c_1}{c_0}.
\]
Under this identification, $\Gamma_i=\{r=r_i\}$, which has constant geodesic
curvature $1/r_i$ with respect to $\nu_i$, and
\[
u(r)=\frac{\log(r/r_0)}{\log(r_1/r_0)}.
\]
\end{teorema}

\begin{proof}
Set $F=|\nabla u|^2$, and note that $0<u<1$ in $\Omega$ by the maximum
principle.

\emph{Step 1: $P$ is constant and $K\equiv0$.} The function
$f=e^{\beta u}$ satisfies \eqref{condf} and \eqref{condphi} with equality for
$n=2$, $k=0$ and $\Phi\equiv0$. Hence, by Theorem~\ref{rigidity1}, $P$ is
constant in $\Omega$, and by continuity $P\equiv P|_{\Gamma_0}=c_0^2>0$. In
particular $\nabla u\neq0$ in $\Omega$, and Remark~\ref{rem_PP} with
$(\log f)''=0$ gives
\begin{equation}\label{identity-n2}
0=\Delta\log P=2K\qquad\text{in }\Omega.
\end{equation}

\emph{Step 2: the Hessian of $u$.} We use the frame and the notation
$u_{ij}$ of Remark~\ref{rem_exact_n2}, so that $u_{11}+u_{22}=0$. From
$\nabla\log P=0$ we get
\[
2\nabla^2u(\nabla u,\cdot)=\beta F\,du,
\]
that is, $u_{11}=\frac\beta2F$ and $u_{12}=0$; since $\Delta u=0$,
$u_{22}=-\frac\beta2F$. Thus
\begin{equation}\label{hess-n2}
\nabla^2u=\beta\,du\otimes du-\frac\beta2|\nabla u|^2g.
\end{equation}
Moreover, $P\equiv c_0^2$ gives
$|\nabla u|=c_0e^{\beta u/2}=c_0(c_1/c_0)^u$.

\emph{Step 3: the cone structure.} Let
$r=\frac{2}{\beta c_0}e^{-\beta u/2}$. Then $|\nabla r|=1$, and
\eqref{hess-n2} gives
\[
\nabla^2r
=\frac{\beta}{2c_0}e^{-\beta u/2}
\big(|\nabla u|^2g-du\otimes du\big)
=\frac1r\big(g-dr\otimes dr\big).
\]
Moreover $r=r_0$ on $\Gamma_0$, $r=r_1$ on $\Gamma_1$, and
$r_1<r<r_0$ in $\Omega$. Exactly as in the proof of
Theorem~\ref{thm:annular-rigidity} (see~\cite[Theorem~4.3.3]{Petersen2016}), the gradient flow of $r$ identifies
$\overline\Omega$ with $[r_1,r_0]\times\Gamma_0$, with $\Gamma_i$
corresponding to $\{r_i\}\times\Gamma_0$, and $g=dr^2+r^2h$, where
$h=r_0^{-2}g|_{\Gamma_0}$. In particular, since $\Omega$ is connected,
$\Gamma_0$ and $\Gamma_1$ are connected. In dimension two, $\Gamma_0$
is a circle of length $|\Gamma_0|$, so
\[
(\Gamma_0,h)\cong
(\mathbb R/\ell\mathbb Z,dt^2),
\qquad
\ell=\frac{|\Gamma_0|}{r_0}.
\]
Consequently, $(\overline\Omega,g)$ is isometric to the annular region
$\{r_1\le r\le r_0\}$ of $\mathcal C_\ell$. Since $\Gamma_1$ corresponds to
$\{r=r_1\}$, we also have $|\Gamma_1|=r_1\ell$, and
$\ell=c_0|\Gamma_0|\log(c_1/c_0)$ by the expression of $r_0$. Finally,
\[
u=-\frac2\beta\log(r/r_0)
=\frac{\log(r/r_0)}{\log(r_1/r_0)},
\]
and the geodesic curvature of $\{r=r_i\}$ is $1/r_i$.
\end{proof}

\begin{observacao}[Non-harmonic equations]\label{rem_k_n2}
In Theorem~\ref{thm:annular-rigidity}, the equation
$\Delta u=\frac{k(n-1)(n-2)}{3}(u+\alpha)$ comes from
equality in \eqref{condphi} for
$f=(u+\alpha)^{\frac{2(n-1)}{n-2}}$: since $f'/f$ depends
on $u+\alpha$, the natural variable is $u+\alpha$, and
$\Phi=\frac{k(n-1)(n-2)}{3}(u+\alpha)$ is the linear solution
of the resulting linear ODE for $\Phi$. For $n=2$ and
$f=e^{\beta u}$ we have $f'/f=\beta$, a translation of $u$
only multiplies $P$ by a constant, and equality in
\eqref{condphi} reads $2\Phi'-3\beta\Phi+2k=0$, whose solutions
are
\[
\Phi(u)=\frac{2k}{3\beta}+C\,e^{\frac32\beta u},
\qquad C\in\mathbb R.
\]
For any such $\Phi$, conditions \eqref{condf} and \eqref{condphi}
hold with equality, and the identity \eqref{exact_n2} reduces to
\[
\Delta\log P+\frac{2\Phi}{|\nabla u|^2}
\langle\nabla\log P,\nabla u\rangle
=2(K-k)+\frac{2\Phi^2}{|\nabla u|^2},
\]
which is nonnegative when $K\ge k$. Hence, if $P$ attains an interior
maximum, Theorem~\ref{rigidity1} shows that
$P$ is constant, and then $\Phi(u)\equiv0$ and $K\equiv k$ in $\Omega$.
Since $u(\Omega)$ is an interval and
$\frac{2k}{3\beta}+Ce^{\frac32\beta s}$
vanishes identically on an interval only if $k=C=0$, we conclude that
$k=0$ and $u$ is harmonic. In other words, for $(k,C)\neq(0,0)$
the function $P$ never attains an interior maximum, exactly as in
dimension $n\ge3$ (see Theorem~\ref{rigidity1}); this is
why we state Theorem~\ref{thm:annular-rigidity-n2} directly in the
harmonic case.
\end{observacao}

\subsection{Rigidity of the overdetermined problem}

\begin{teorema}\label{rigidity_n2}
Let $(M^2,g)$ be a surface with $K\ge0$, endowed with a closed conformal
vector field $X$ with conformal factor $\varphi$. Let
$\Omega_1\Subset\Omega_0\Subset M$ be smooth domains such that
$\Omega=\Omega_0\setminus\overline\Omega_1$ is connected, and let
$u\in C^{2}(\overline\Omega)$ be a solution of \eqref{overelect_harm} with
$c_1>c_0>0$. Assume that $\langle X,\nu_i\rangle>0$ on $\Gamma_i$, $i=0,1$,
and that \eqref{cond2_phi} holds. Then:
\begin{enumerate}
\item[(i)] $\varphi\equiv\lambda$ on $\overline\Omega$ for some constant
$\lambda>0$;
\item[(ii)] $|\nabla u|=c_0\,(c_1/c_0)^{u}$ in $\Omega$, and $K\equiv0$ in
$\Omega$;
\item[(iii)] $\Gamma_0$ and $\Gamma_1$ are connected, and
$(\overline\Omega,g)$ is isometric to the annular region
$\{r_1\le r\le r_0\}$ of $\mathcal C_\ell$, where
\[
r_i=\frac{1}{c_i\log(c_1/c_0)},
\qquad
\ell=\frac{|\Gamma_0|}{r_0}=c_0|\Gamma_0|\log\frac{c_1}{c_0},
\]
with $\Gamma_i=\{r=r_i\}$ and
$u=\frac{\log(r/r_0)}{\log(r_1/r_0)}$.
\end{enumerate}
\end{teorema}

\begin{proof}
By the maximum principle, $0<u<1$ in $\Omega$, and
$u\in C^\infty(\overline\Omega)$.
We use $C=c_0|\Gamma_0|=c_1|\Gamma_1|$ from Remark~\ref{rem_cond2},
and write $s_i=\langle X,\nu_i\rangle>0$ and
$S_i=\int_{\Gamma_i}s_i\,dA$.

\emph{Step 1: $\varphi$ is constant.} The first part of the proof of
Theorem~\ref{rigidity2} applies verbatim with $n=2$: we have
$\nabla\varphi=-aX$, where $a=K\ge0$ away from the zeros of $X$ and
$a=0$ at the zeros, and
$w=\langle X,\nabla u\rangle$ satisfies
$\Delta w=-(n-2)\langle\nabla\varphi,\nabla u\rangle=0$.
Since $w=-c_is_i<0$ on $\Gamma_i$, the maximum principle gives $w<0$ in
$\Omega$, so $\langle\nabla\varphi,\nabla u\rangle=-aw\ge0$. By
\eqref{cond2_phi} and Remark~\ref{rem_cond2} this function vanishes
identically, hence $a\equiv0$ and $\varphi\equiv\lambda$ on
$\overline\Omega$.

\emph{Step 2: Pohozaev and Minkowski identities.} The field
$Y=\langle X,\nabla u\rangle\nabla u-\frac12|\nabla u|^2X$
satisfies
$\operatorname{div}Y=\frac{2-n}{2}\lambda|\nabla u|^2=0$
by \eqref{div_Y}. Since $\nabla u=-c_i\nu_i$ on $\Gamma_i$,
$\langle Y,\eta\rangle=\frac12c_0^2s_0$ on $\Gamma_0$ and
$-\frac12c_1^2s_1$ on $\Gamma_1$, so the divergence theorem in
$\Omega$ gives
\begin{equation}\label{poho_n2_lambda}
c_0^2S_0=c_1^2S_1.
\end{equation}
Moreover, by the Minkowski formula \eqref{mink_formula},
\[
\int_{\Gamma_i}H_is_i\,dA=\lambda|\Gamma_i|.
\]

\emph{Step 3: $P$ is constant.} Let $\beta=2\log(c_1/c_0)>0$ and
$P=|\nabla u|^2e^{-\beta u}$. Then
$P|_{\Gamma_0}=c_0^2=c_1^2e^{-\beta}=P|_{\Gamma_1}$,
and, by Remark~\ref{rem_PP}, $\Delta\log P=2K\ge0$ where
$\nabla u\neq0$. On $\Gamma_i$, $0=\Delta u
=\nabla^2u(\nu_i,\nu_i)+H_iu_{\nu_i}$ gives
$\nabla^2u(\nu_i,\nu_i)=c_iH_i$, and by \eqref{der_P} with
$f=e^{\beta u}$,
\begin{equation}\label{normal_n2}
\frac{\partial P}{\partial\nu_i}
=2c_i^2e^{-\beta u}(\kappa_i-H_i),
\qquad
\kappa_i:=\frac\beta2c_i=c_i\log\frac{c_1}{c_0}.
\end{equation}
Suppose that $P$ is not constant. By Theorem~\ref{rigidity1}, applied as in
Step~1 of the proof of Theorem~\ref{thm:annular-rigidity-n2}, $P$ does not
attain its maximum in $\Omega$, so $P<c_0^2$ in $\Omega$. Since
$|\nabla u|=c_i>0$ on $\Gamma_i$, $\log P$ is subharmonic in a
one-sided neighbourhood of $\partial\Omega$, and Hopf's lemma gives
$P_\eta>0$ on $\partial\Omega$. By \eqref{normal_n2},
\[
H_0<\kappa_0\quad\text{on }\Gamma_0,
\qquad
H_1>\kappa_1\quad\text{on }\Gamma_1.
\]
On the other hand, by Step~2 and $c_0|\Gamma_0|=c_1|\Gamma_1|$,
\[
\begin{aligned}
&c_0\int_{\Gamma_0}(\kappa_0-H_0)s_0
+c_1\int_{\Gamma_1}(H_1-\kappa_1)s_1\\
&\qquad=
\frac\beta2\big(c_0^2S_0-c_1^2S_1\big)
+\lambda\big(c_1|\Gamma_1|-c_0|\Gamma_0|\big)=0,
\end{aligned}
\]
while the left-hand side is positive, a contradiction. Hence $P$
is constant.

\emph{Step 4: conclusion.} Since $P$ is constant, it attains its maximum
at interior points, and Theorem~\ref{thm:annular-rigidity-n2} gives
(ii) and (iii). By \eqref{normal_n2}, $H_0\equiv\kappa_0>0$, and the
Minkowski formula gives $\lambda|\Gamma_0|=\kappa_0S_0>0$, so
$\lambda>0$.
\end{proof}

\begin{observacao}[The cone angle]\label{rem_angle_n2}
In the situation of Theorem~\ref{thm:annular-rigidity-n2}
(and hence of Theorem~\ref{rigidity_n2}), the Gauss--Bonnet
formula relates the total angle $\ell$ of $\mathcal C_\ell$
to the curvature of the region enclosed by $\Gamma_0$.
Indeed, $\Gamma_0$ is connected and has constant geodesic
curvature $1/r_0$ with respect to $\nu_0$, so that
\[
\int_{\Gamma_0}H_0=\frac{|\Gamma_0|}{r_0}=\ell,
\qquad\text{and}\qquad
\int_{\Omega_0}K+\ell=2\pi\chi(\Omega_0).
\]
Since $K\ge0$ and $\ell>0$, we get $\chi(\Omega_0)>0$;
as $\overline\Omega_0$ is a compact surface with one boundary
component, this forces $\chi(\Omega_0)=1$, i.e., $\Omega_0$
is a topological disc. Since $K\equiv0$ in $\Omega$, we obtain
\[
\ell=2\pi-\int_{\Omega_0}K=2\pi-\int_{\Omega_1}K\le2\pi :
\]
the angle defect of the cone equals the total curvature of the region
enclosed by the inner plate $\Gamma_1$, which plays the role of the vertex.
Since $\mathcal C_\ell$ is the Euclidean plane exactly when $\ell=2\pi$,
$\overline\Omega$ is isometric to a Euclidean annulus
$\{r_1\leq|x|\leq r_0\}\subset\mathbb R^2$ if and only if
$K\equiv0$ in $\Omega_1$. In particular, if $M=\mathbb R^2$,
then $\Gamma_0$ and $\Gamma_1$ are concentric circles, since
a local isometry between connected open subsets of $\mathbb R^2$
is the restriction of a rigid motion.
\end{observacao}

\begin{observacao}[Position of the boundary for $n=2$]
\label{rem_position_n2}
The proof of Proposition~\ref{prop_position} applies verbatim
in the situation of Theorem~\ref{rigidity_n2}, with
$(\Sigma,h)=(\mathbb R/\ell\mathbb Z,dt^2)$.
If $a\not\equiv0$, then $a''+a=0$ has a nontrivial
$\ell$-periodic solution, so $\ell\in2\pi\mathbb N$;
by Remark~\ref{rem_angle_n2}, $\ell\le2\pi$, hence
$\ell=2\pi$, $K\equiv0$ in $\Omega_1$, and
$\overline\Omega$ is isometric to a Euclidean annulus.
Therefore, either
$X=\lambda r\,\partial_r$ on $\overline\Omega$
(and $\Gamma_i$ are level sets of $|X|$), or
$\overline\Omega$ is a Euclidean annulus and the Gaussian
curvature vanishes on the whole disc $\Omega_0$.
\end{observacao}


\section*{Funding}

A. Freitas was partially supported by the Brazilian National Council for Scientific and Technological Development (CNPq), under Grants No. 308141/2025-3, No. 406078/2025-4. M. Santos was partially supported by the Brazilian National Council for Scientific and Technological Development (CNPq), under grant 309174/2026-0. A. Freitas and M. Santos also acknowledges support from the Paraíba State Research Foundation (FAPESQ), Brazil, Grant 2453/2026. This study was financed, in part, by the São Paulo Research Foundation (FAPESP), Brazil, Process Number 2026/10743-0. 

\section*{Acknowledgements}
Allan Freitas wishes to thank IME/USP and IMECC/UNICAMP for the stimulating scientific environment and support provided during the development of part of this work. In particular, he is grateful to Paolo Piccione and Lino Grama for their warm hospitality and constant encouragement. Alberto Roncoroni is member of the GNSAGA, Gruppo Nazionale per le Strutture Algebriche, Geometriche e le loro Applicazioni of INdAM.

\end{document}